\documentclass[11pt, letterpaper]{amsart}
\usepackage{amsmath}
\usepackage{amssymb}
\usepackage[left=1in,right=1in,bottom=0.8in,top=0.8in]{geometry}
\usepackage{amsfonts}
\usepackage{graphicx}
\usepackage[font=small,labelfont=bf]{caption}
\usepackage{epstopdf}
\usepackage{hyperref}
\usepackage[dvipsnames]{xcolor}
\usepackage{amsthm}
\usepackage{float}
\usepackage{pgfplots}
\usepackage{listings}
\usepackage{longtable}
\usepackage{mathrsfs}
\usepackage{bbm}
\usepackage{euscript}
\usepackage{mathtools}
\usepackage{tikz}
\usepackage{comment}
\usepackage{tikz-cd}
\usepackage{amsxtra}
\usepackage{pifont}
\usepackage{amsbsy}
\usepackage{wasysym}
\usepackage{calligra}
\usepackage{url}
\usepackage{enumerate}
\usepackage[
backend=biber,
style=alphabetic,
]{biblatex}

\makeatletter
\renewcommand{\tocsection}[3]{%
  \indentlabel{\@ifnotempty{#2}{\bfseries\ignorespaces#1 #2.\quad}}\bfseries#3}
  \renewcommand{\tocsubsection}[3]{%
  \indentlabel{\hspace{2.5em}\@ifnotempty{#2}{\ignorespaces#1 #2.\quad}}#3}
\makeatother

\newtheorem{theorem}{Theorem}[section]

\newtheorem{proposition}[theorem]{Proposition}
\newtheorem{lemma}[theorem]{Lemma}

\theoremstyle{definition}

\theoremstyle{remark}

\definecolor{energy}{RGB}{114,0,172}
\definecolor{refblue}{RGB}{30,90,180}
\definecolor{freq}{RGB}{45,177,93}
\definecolor{spin}{RGB}{251,0,29}
\definecolor{signal}{RGB}{203,23,206}
\definecolor{circle}{RGB}{217,86,16}
\definecolor{average}{RGB}{203,23,206}

\colorlet{shadecolor}{gray!20}
\pgfplotsset{compat=1.9}

\usepgflibrary{fpu}

\newcommand{\ZZ}{\mathbb{Z}}

\newcommand{\QQ}{\mathbb{Q}}
\newcommand{\CC}{\mathbb{C}}
\newcommand{\GG}{\mathbb{G}}

\newcommand{\PP}{\mathbb{P}}

\newcommand{\bA}{\mathbb{A}}

\newcommand{\FF}{\mathbb{F}}

\newcommand{\cO}{\mathcal{O}}

\newcommand{\cEnd}{\mathscr{E}\text{\kern -3pt {\calligra\large nd}}\,}
\newcommand{\cBun}{\mathscr{B}\text{\kern -3pt {\calligra\large un}}\,}
\newcommand{\cCoh}{\mathscr{C}\text{\kern -3pt {\calligra\large oh}}\,}

\newcommand{\Gal}{\operatorname{Gal}}

\newcommand{\Hom}{\operatorname{Hom}}
\newcommand{\cHom}{\mathscr{H}\text{\kern -3pt {\calligra\large om}}\,}
\newcommand{\id}{\operatorname{id}}

\newcommand{\Pic}{\operatorname{Pic}}

\DeclareMathOperator{\SB}{SB}

\newcommand{\Lef}{\mathbb L}

\hypersetup{colorlinks=true,linkcolor=refblue,citecolor=refblue,urlcolor=refblue}
\numberwithin{equation}{section}
\usepackage[T1]{fontenc}
\usepackage{lmodern,booktabs,microtype}

\makeatletter
\@ifundefined{U+wasy}{\input{uwasy.fd}}{}
\makeatother
\DeclareFontShape{U}{wasy}{b}{n}{<-> wasyb10}{}

\providecommand{\Nm}{\operatorname{Nm}}

\hypersetup{pdftitle={Retract rational complex varieties that are not stably rational},pdfauthor={Ting Gong, Jinting Liang, and Shitan Xu}}
\title[Retract rationality and stable rationality]{Retract rational complex varieties\\that are not stably rational}
\author[Ting Gong]{Ting Gong}
\address{Department of Mathematics\\University of Washington\\Seattle, WA 98195-4350, USA}
\email{tgong2@uw.edu}

\author[Jinting Liang]{Jinting Liang}
\address{Department of Mathematics\\University of British Columbia\\Vancouver, BC V6T 1Z2, Canada}
\email{liangj@math.ubc.ca}

\author[Shitan Xu]{Shitan Xu}
\address{Beijing International Center for Mathematical Research\\Peking University\\100871, Beijing, China}
\email{shitanxu@bicmr.pku.edu.cn}
\date{December 12, 2026}

\begin{document}

\begin{abstract}
We construct a smooth projective complex sixfold which is retract rational but not stably rational.
\end{abstract}

\maketitle

\section{Introduction}

A geometrically integral variety $X$ over a field $k$ is \emph{stably rational}
if $X\times\PP^m$ is rational for some $m\geq0$. It is \emph{retract rational}
if there are nonempty open subsets $U\subset X$ and $V\subset\bA^n_k$ and
$k$-morphisms $U\to V\to U$ whose composition is the identity on $U$
\cite[\S 3]{Sal}, \cite[Lemma~2.1(iv)]{CT19}.

Stable rationality implies retract rationality over infinite fields
\cite[Lemma~2.1]{CT19}. The converse fails for certain four-dimensional tori
over nonclosed fields \cite[Theorem~1.9(ii)]{HY17}. Over algebraically closed
fields, it was open whether every retract rational variety is stably rational
\cite[p.~637]{SchSurvey}. In this paper, we give a counterexample over $\CC$.

\begin{theorem}\label{thm:exist}
There exists a smooth projective integral complex sixfold $X$ which is retract rational and not stably rational. 
\end{theorem}

We construct a sixfold fibered over a rational surface. Its generic fiber is
birational to a retract rational four-dimensional torus. We prove stable
irrationality using the motivic volume formula in \cite[Corollary~3.1.4]{NS}.

\section*{Acknowledgements}\label{sec:ack}
 We would like to thank Zhiyu Tian for his invaluable discussions and support. We thanks Lu Qi, Jie Xu, Zheng Xu, and Qizheng Yin for useful discussions and encouragement during the preparation of this work. JL was supported in part by the Natural Sciences and Engineering Research Council of Canada.

\section*{AI disclosure}
The authors used ChatGPT and Codex to develop arguments and constructions,
carry out calculations, check references and review the proofs. We rewrote
the paper to make it more accessible. The authors take full responsibility for
the mathematical correctness of the paper.

\section{Construction}\label{sec:torus}
Let $k=\CC$ and $\Omega=\FF_5$. Let
$G=\{a\mapsto ua+v\mid u\in\FF_5^\times,\ v\in\FF_5\}$
be the affine group of $\Omega$. Then $G$ is generated by
$s(a)=a+1$ and $r(a)=2a$. We have $s^5=r^4=1$ and $rsr^{-1}=s^2$. Hence
$G\simeq C_5\rtimes C_4$. Let $H=\langle\iota\rangle$ be a cyclic group of
order two and let $\Gamma=G\times H$.
Consider the split torus
$$
T_0=\left\{(x_a)_{a\in\Omega}\in\mathbb G_m^\Omega\cong \mathbb G_m^5
\ \middle|\ \prod_{a\in\Omega}x_a=1\right\}
\simeq\mathbb G_m^4.
$$
We let $G$ act on $T_0$ by permutation of the coordinates
and let $\iota$ act by inversion,
$$
g\cdot(x_a)_{a\in\Omega}
=(x_{g^{-1}(a)})_{a\in\Omega},\quad
\iota\cdot(x_a)_{a\in\Omega}
=(x_a^{-1})_{a\in\Omega}.
$$
Since the two actions commute, we obtain an action of
$\Gamma$ on $T_0$. The exact sequence of $G$-equivariant tori
$$
1\longrightarrow T_0
\longrightarrow\mathbb G_m^\Omega
\longrightarrow\mathbb G_m
\longrightarrow 1,
$$
where $\GG_m^\Omega\to\GG_m$ is given by multiplication of the coordinates and
$G$ acts trivially on $\GG_m$, induces an exact sequence of $G$-lattices
$$
0\longrightarrow\mathbb Z
\longrightarrow\mathbb Z[\Omega]
\longrightarrow M^*
\longrightarrow 0.
$$
Here $1$ maps to $\sum_{a\in\Omega}[a]$. The character lattice of $T_0$ is
$M^*=\ZZ[\Omega]/\ZZ\bigl(\sum_{a\in\Omega}[a]\bigr)$, where $g\in G$ acts by
$[a]\mapsto[g(a)]$. Let $M$ be the $\Gamma$-lattice whose restriction to $G$ is
$M^*$ and on which $\iota$ acts by $-1$.
In particular, $M$ is the character lattice of $T_0$
with the above action of $\Gamma$.

Let $F\supset k$ and let $E/F$ be a finite Galois extension. Fix an isomorphism
of $\Gal(E/F)$ with $G$ or $\Gamma$. The \emph{twist} of $T_0$ by $E/F$ is the
$F$-torus with coordinate ring $E[M]^{\Gal(E/F)}$, where the action on
$E[T_0]=E[M]$ is given by
$$
\gamma\cdot(c\chi^m)
=\gamma(c)\chi^{\gamma\cdot m},
$$
where $c\in E$, $m\in M$, and $\chi^m$ is the character
corresponding to $m$. 

Let $\overline{T}_0$ be the closure of $T_0$ in $(\PP^1)^\Omega$, where
$[u_a:v_a]$ are the homogeneous coordinates on the $a$-th copy of $\PP^1$ and
$x_a=u_a/v_a$. The action of $G$ extends to $(\PP^1)^\Omega$ by permutation of
the factors, while $\iota$ acts by interchanging $u_a$ and $v_a$ for all
$a\in\Omega$. In particular, $\overline{T}_0$ is $\Gamma$-invariant.
By functorial resolution of singularities \cite[Theorem~6.1]{BMT11}, we
obtain a smooth projective $\Gamma$-equivariant compactification $P_0$ of $T_0$.

\begin{lemma}\label{lem:retract}
The twist of $T_0$ by any $\Gamma$-Galois extension
$E/F$ with $F\supset k$ is retract rational.
\end{lemma}

\begin{proof}
By the construction above, the character lattice of
the twist is $M$. This is the $\Gamma$-lattice in
case~(3) of \cite[Proposition~5.19]{Lem17}, whose
associated integral matrix group has GAP ID
$(4,31,2,2)$. The lemma then follows from
\cite[Theorem~1.9(ii) and Table~2]{HY17}.
\end{proof}

Let $H$ act on any algebraic torus by inversion.

\begin{proposition}\label{prop:pic}
Let $T$ be the twist of $T_0$ by a $G$-extension
$E/F$ with $F\supset k$. For $n\geq 1$ and $F$-tori
$T_1,\ldots,T_n$ of dimension at least two, $T^n$ and
$\prod_{j=1}^n(T_j/H)$ are not stably birational over $F$.
\end{proposition}

\begin{proof}
Suppose otherwise. Fix an algebraic closure $\bar F$ of $F$ containing $E$.
Let $P_T$ be the twist of $P_0$ by $E/F$. Let $U=\prod_j(T_j\setminus T_j[2])$
and let $Y$ be a smooth projective compactification of the dense open
$U/H^n\subset\prod_j(T_j/H)$. Then $P_T^n$ and $Y$ are stably birational
over $F$. By \cite[Theorem~3.17(a)]{CT19} and the projective bundle formula,
their geometric Picard groups become isomorphic as $\Gal(\bar F/F)$-modules
after adding permutation modules, that is, modules with a basis permuted by the group.

Let $R=\ZZ_{(5)}$. We first show that $\Pic(Y_{\bar F})\otimes R$
is a permutation module. Since $\dim T_j\geq2$ and $T_j[2]$ is finite,
the complement of $U$ in $\prod_j T_j$ has codimension at least two.
Thus $\Pic(U_{\bar F})=\Pic((\prod_j T_j)_{\bar F})=0$ and the units on
$U_{\bar F}$ modulo constants are the characters of the product torus.
Each factor of $H^n$ negates the corresponding characters, so
$(U/H^n)_{\bar F}$ has only constant units.
The action on $U$ is free, so $\pi\colon U\to U/H^n$ is finite \'etale
of degree $2^n$. Since $\pi_{\bar F}^*=0$, we have
$$
 2^n\id=\Nm_{\pi_{\bar F}}\circ\pi_{\bar F}^*=0
$$
on $\Pic((U/H^n)_{\bar F})$. As $2$ is a unit in $R$, the divisor sequence
gives a basis of $\Pic(Y_{\bar F})\otimes R$ consisting of the classes of the
geometric boundary prime divisors.

\begingroup
\setlength{\abovedisplayskip}{4.55pt plus 2.25pt}
\setlength{\belowdisplayskip}{\abovedisplayskip}
It follows that there are permutation $\Gal(\bar F/F)$-modules $Q_1,Q_2$
over $R$ such that
$$
  A\oplus Q_1\simeq Q_2,\qquad A=\Pic((P_T^n)_{\bar F})\otimes R.
$$
Since $(T^n)_{\bar F}$ is a split torus with character lattice $(M^*)^{\oplus n}$,
the divisor sequence for $T^n\subset P_T^n$ gives
\begin{equation}\label{eq:boundary}
  0\longrightarrow (M_R^*)^{\oplus n}\longrightarrow B
    \longrightarrow A\longrightarrow 0,\qquad M_R^*=M^*\otimes R,
\end{equation}
where $B$ is free over $R$ on the geometric boundary prime divisors of $P_T^n$.
These are defined over $E$ since $(P_T,T)_E\simeq(P_0,T_0)_E$ and $k$ is
algebraically closed. Thus $B$ is a permutation $G$-module and the action
on $A$ factors through $G$. Taking $\Gal(\bar F/E)$-invariants in
$A\oplus Q_1\simeq Q_2$ shows that $A$ is stably permutation over $G$.
Indeed, the orbit sums of each permutation basis give a basis of the
invariants permuted by $G$.
\par\endgroup

Let $P=\langle s\rangle$ and $N=\sum_{i=0}^4s^i$. Let
$C(L)=\widehat H^0(P,L)=L^P/NL$ for any finitely generated
$R[G]$-module $L$. This is an $\FF_5$-vector space since $N$ acts by five on $L^P$.
Since $r$ normalizes $P$, it acts on $C(L)$, and $r^4=1$ makes this action
semisimple over $\FF_5$. If $L$ is a permutation module, the elements of a
permutation basis fixed by $P$ give a basis of $C(L)$, since the other
$P$-orbit sums are norms.
The cycles of $r$ have length one, two or four. Only four-cycles contribute
the eigenvalues $2$ and $3$, each once. Since $C$ commutes with direct sums,
the two multiplicities are equal whenever $L$ is stably permutation.

On $M_R^*$ we have $N[a]=\sum_{b\in\Omega}[b]=0$, so $(M_R^*)^P=0$
by torsion-freeness. Moreover, $H^1(P,B)=0$ by Shapiro's lemma, since
$\Hom(J,R)=0$ for every subgroup $J\subseteq P$.
Taking $P$-invariants in \eqref{eq:boundary} gives an injection
$B^P\hookrightarrow A^P$ with cokernel $H^1(P,M_R^*)^{\oplus n}$.
Since $B\to A$ is surjective, the restriction $NB\to NA$ of this injection is
an isomorphism.
Quotienting by the norms gives an $r$-equivariant exact sequence
$$
  0\longrightarrow C(B)\longrightarrow C(A)\longrightarrow
       H^1(P,M_R^*)^{\oplus n}\longrightarrow 0.
$$

A cocycle $z\colon P\to M_R^*$ satisfies $z(s^i)=\sum_{j=0}^{i-1}s^jz(s)$
for $i\geq1$. The only condition on $z(s)$ is $Nz(s)=0$, which holds
automatically. Since coboundaries give precisely $(s-1)M_R^*$ at $s$,
evaluation at $s$ gives the first isomorphism in
$$
 H^1(P,M_R^*)\simeq M_R^*/(s-1)M_R^*\simeq\FF_5.
$$
For the second, all $[a]$ coincide in the quotient, with the sole relation $5[0]=0$.
Thus $r$ acts trivially there. Its action on cocycles also involves conjugation.
Since $r^{-1}sr=s^3$, we have
$$
  (rz)(s)=r\bigl(z(r^{-1}sr)\bigr)=r\bigl((1+s+s^2)z(s)\bigr)
                \equiv 3z(s)\pmod{(s-1)M_R^*}.
$$
Thus $r$ acts by $3$ on $H^1(P,M_R^*)$. By semisimplicity, multiplicities
add in the exact sequence. Since $B$ is a permutation module, it follows that
$$
 \dim_{\FF_5}\ker(r-3\id_{C(A)})-\dim_{\FF_5}\ker(r-2\id_{C(A)})=n,
$$
contradicting the fact that $A$ is stably permutation.
\end{proof}

\section{The degeneration}\label{sec:model}

In this section, we construct a family of sixfolds using a pencil on a rational surface.

Let $\zeta\in k$ be a primitive fifth root of unity. We let $G$ act on
$B'_0=\PP^1_u\times\PP^1_z$ by
$$
 s(u,z)=(\zeta u,\zeta^2z),\qquad r(u,z)=(z,u^{-1}).
$$
Here $s$ and $r$ have orders five and four, respectively, and $rsr^{-1}=s^2$.
Any nontrivial stabilizer contains $s$ or some $s^br^2$, so either
$u,z\in\{0,\infty\}$ or $u^2=\zeta^b$ and $z^2=\zeta^{2b}$.

Consider two general members of a sufficiently high multiple of a very
ample system on $B'_0/G$. They avoid the images of the above points and,
by Bertini, are smooth and transverse. Pulling back their pencil
to $B'_0$ and blowing up its base points, we get a $G$-invariant morphism
$f'\colon B'\to\PP^1$. Let $B=B'/G$, $D'=(f')^{-1}(0)$ and $D=D'/G$,
where $0$ corresponds to the first member.

Since $B'$ is rational, a smooth projective model of $B$ is unirational,
hence rational by Castelnuovo's theorem \cite[Corollary~V.5]{Beauville}.
The pullback of the first member to $B'_0$ is a smooth curve of
bidegree $(a,b)$ with $a,b$ arbitrarily large. It is isomorphic to $D'$
and is connected since $H^1(B'_0,\cO(-a,-b))=0$. Thus $D'\to D$ is a
connected \'etale $G$-cover. By adjunction and Riemann--Hurwitz,
$$
 20(g(D)-1)=g(D')-1=(a-1)(b-1)-1>0.
$$

Let $\Delta\subset\bA^1_\tau$ be an open neighborhood of $0$ such that
$f'$ is smooth over $\tau$ and $2\tau$ for all $\tau\in\Delta$.
In $B'\times\Delta\times\PP^1_w$ consider the hypersurface $\mathcal V$
given by\phantomsection\label{eq:cover}
$$
 (w^2-1)f'=(2w^2-1)\tau,
$$
where we homogenize in $f'$ and $w$. Each fiber is a Cartier divisor in
$B'\times\PP^1_w$, so $\mathcal V$ is flat over $\Delta$. We let $G$
fix $w$ and let $\iota$ act by $w\mapsto-w$ over $B'\times\Delta$.
For $\tau\ne0$, we get the double cover $w^2=(f'-\tau)/(f'-2\tau)$
branched along the two disjoint smooth fibers $f'=\tau$ and $f'=2\tau$.
Since the ratio is regular at the poles of $f'$ and
$(f'-\tau,f'-2\tau)=(f',\tau)$ near $D'\times\{0\}$, the closure of
its graph is the blowup of $B'\times\Delta$ along $D'\times\{0\}$.
Pulling back by $w\mapsto w^2$ gives $\mathcal V$.

Both branch curves specialize to $D'$. By the above equation,
$\mathcal V_0$ consists of two copies of $B'$ at $w=\pm1$ and
$D'\times\PP^1_w$ intersecting each along $D'$. Near either intersection, we have
$$
 \tau=f'y,\qquad y=\frac{w^2-1}{2w^2-1}.
$$
Here $f'$ and $y$ are local parameters along $D'$ and at $w=\pm1$,
respectively. Hence $\mathcal V$ is smooth and $\mathcal V\to\Delta$
is smooth away from the two intersections.

Let $\mathcal X=(\mathcal V\times P_0)/\Gamma$ for the diagonal action.
The tensor product of the $\Gamma$-translates of a relatively ample line
bundle has a natural $\Gamma$-linearization. Taking its invariant section
ring, we see that $\mathcal X$ is projective over $\Delta$.
Let $\widetilde{\mathcal X}\to\mathcal X$ be the functorial resolution
in \cite[Theorem~6.1]{BMT11}.

Let $K=\bigcup_{e\geq1}k((t^{1/e}))$, which is algebraically closed by
the Newton--Puiseux theorem. Let $\mathcal V_K$ and $X_K$ be the fibers
of $\mathcal V$ and $\widetilde{\mathcal X}$ at $\tau=t$, respectively.
Then $X_K$ is projective over $K$ and smooth by generic smoothness.

\begin{lemma}\label{lem:total}
$X_K$ is an integral sixfold which is retract rational over $K$.
\end{lemma}

\begin{proof}
Notice that $(f'-t)/(f'-2t)$ has order one along each component of
$f'=t$ on $B'_K$. Hence it is not a square in $K(B')$ and $\mathcal V_K$
is integral. Since $\mathcal V_K\to B_K$ has degree $2|G|=|\Gamma|$
and $\Gamma$ acts faithfully over $B_K$, $K(\mathcal V_K)/K(B)$ is a
$\Gamma$-Galois extension.

By construction, $X_K$ is integral and birational to
$(\mathcal V_K\times P_0)/\Gamma$. Over the generic point of $B_K$,
the coordinate ring of $(\mathcal V_K\times T_0)/\Gamma$ is
$(K(\mathcal V_K)[M])^\Gamma$, where $\Gamma$ acts by inverse pullback.
In other words, the generic fiber of $X_K\to B_K$ is birational to the
twist of $T_0$ by the above extension. This four-dimensional torus is
retract rational by Lemma~\ref{lem:retract}. Since $B_K$ is a rational
surface, the lemma follows from \cite[Lemma~2.5]{SchNorm}.
\end{proof}

\begin{proposition}\label{prop:model}
The special fiber of $\widetilde{\mathcal X}\to\Delta$ is reduced with
two smooth irreducible components $A$ and $Z$ intersecting transversely
along a smooth irreducible divisor $Y$. We have
$$
 A\sim_{\mathrm{bir}}(B'\times P_0)/G,\qquad
 Z\sim_{\mathrm{bir}}(D'\times\PP^1_w\times P_0)/\Gamma,\qquad
 Y\simeq(D'\times P_0)/G.
$$
\end{proposition}

\begin{proof}
Since taking invariants commutes with reduction modulo $\tau$ in
characteristic zero, $\mathcal X_0=(\mathcal V_0\times P_0)/\Gamma$ is
reduced. Notice that $\iota$ interchanges the two copies of $B'$ and
preserves $D'\times\PP^1_w$. The stabilizer of either copy of $B'$ is $G$.
Hence $\mathcal X_0$ has two irreducible components whose strict transforms
$A$ and $Z$ have the above birational descriptions.

Since $\iota$ interchanges the two intersections and $G$ acts freely on
$D'$, the quotient map is \'etale along them. By the local equation
$\tau=f'y$, $\mathcal X$ is smooth there and the two components intersect
transversely. Hence the resolution is an isomorphism near the intersection
and $Y=A\cap Z\simeq(D'\times P_0)/G$.

We now check that the special fiber is smooth away from $Y$ and has no other component.
For each point of $\mathcal X_0$ outside the intersection, we construct
an \'etale neighborhood $U\to\mathcal X$ with a smooth morphism
$U\to\Delta\times S$ over $\Delta$. In each case, the equation descends since
it is invariant under the group in question and taking invariants is exact.

Let $U$ be the open subset of $(\mathcal V\times P_0)/G$ given by $f'\ne0$ and
$w\ne\infty$. Let $S=((B'\setminus D')\times P_0)/G$.
Since $1/f'$ is regular on $B'\setminus D'$, the equation of $U$ over
$\Delta\times S$ is
$$
 w^2-1=(2w^2-1)\tau/f'.
$$
At $\tau=0$ the two roots $\pm1$ are simple and are interchanged by
$\iota$. Hence both $U\to\Delta\times S$ and $U\to\mathcal X$ are
\'etale near these points.

Now let $U$ be the open subset of $(\mathcal V\times P_0)/H$ given
by $w^2\ne1$. Let $W=\PP^1_w\setminus\{\pm1\}$ and $S=(W\times P_0)/H$.
Notice that $v=(2w^2-1)/(w^2-1)$ is regular on $W$, even at $w=\infty$, and
descends to $S$.
The equation $f'=\tau v$ gives
$$
 U\simeq B'\times_{\PP^1}(\Delta\times S),
$$
where the two maps to $\PP^1$ are $f'$ and $\tau v$, respectively.
Since $f'$ is smooth over $0$, $U\to\Delta\times S$ is smooth along
$\tau=0$. Also, $U\to\mathcal X$ is \'etale there since $G$ acts freely on $D'$.

Let $\widetilde S\to S$ be the functorial resolution. After shrinking
$U$ in either case, functoriality for smooth morphisms
\cite[Theorem~6.1]{BMT11} gives
$$
 \widetilde{\mathcal X}\times_{\mathcal X}U
 \simeq U\times_{\Delta\times S}(\Delta\times\widetilde S).
$$
The right-hand side is smooth over $\Delta\times\widetilde S$, hence over
$\Delta$. Each irreducible component of its special fiber is
open in this fiber, so its image in $\widetilde S$ is open. Since
$\widetilde S$ is irreducible, each component contains a nonempty open
subset over the smooth locus of $S$, where the resolution is an isomorphism.
These charts cover the special fiber away from $Y$. Since the resolution
is also an isomorphism near $Y$, no other component occurs.
\end{proof}

\section{Stable irrationality}\label{sec:proof}

In this section, we prove Theorem~\ref{thm:exist} using the motivic
volume of $X_K$. 

\begin{lemma}\label{lem:diff}
For any $n\geq1$, $Y^n$ and $Z^n$ are not stably birational over $k$.
\end{lemma}

\begin{proof}
Let $F=k(D)$ and $E=k(D')$. Let $T$ be the twist of $T_0$ by $E/F$.
By construction, the generic fiber of $Y\to D$ is birational to $T$. Taking the
quotient first by $G$ and then by $H$,
we get $F(T)(w)^H$ as the function field of the generic fiber of
$Z\dashrightarrow D$. Since $\iota(w)=-w$, we have $\iota(q)=q^{-1}$
for $q=(1+w)/(1-w)$. Hence this fiber is birational
to $(T\times\GG_m)/H$, where $H$ acts by inversion on both factors.

Suppose there exists a birational map
$\varphi\colon Y^n\times\PP^a\dashrightarrow Z^n\times\PP^b$.
We claim that $\varphi$ induces a birational map of $D^n$ to itself.
Indeed, both geometric generic fibers over $D^n$ are unirational.
Since $g(D)>1$, any rational map from a projective space to $D^n$
is constant on general lines, hence constant. Let $F_n=k(D^n)$. On the
generic fiber, the composition of $\varphi$ with the projection to $D^n$
is defined over $F_n$. Its constant value on the geometric generic fiber
is thus Galois invariant and gives a rational map $D^n\dashrightarrow D^n$.
Applying the same argument to $\varphi^{-1}$ gives its inverse since both
projections to $D^n$ are dominant.

Let $\sigma$ denote pullback on $F_n$ by this birational map.
Let $S_j$ be the base change of $T$ via the $j$-th projection $D^n\to D$
and let $T_j=\sigma^*(S_j\times\GG_m)$. Taking the generic fibers and
pulling back the second one by $\sigma$, we get from $\varphi$ a
birational map over $F_n$
$$
 \left(\prod_{j=1}^n S_j\right)\times\PP^a
 \dashrightarrow\left(\prod_{j=1}^n(T_j/H)\right)\times\PP^b.
$$
Consider the $G^n$-cover $(D')^n\to D^n$. Let $E_n=k\bigl((D')^n\bigr)$
and let $L$ be the fixed field of the diagonal copy of $G$ in
$\Gal(E_n/F_n)=G^n$. The $j$-th projection $G^n\to G$ defining $S_j$
restricts to the identity on the diagonal. Hence over $L$ all the $S_j$
are isomorphic to the same twist of $T_0$ by $E_n/L$. Since each $T_j$
is a five-dimensional torus, this contradicts Proposition~\ref{prop:pic}
over $L$.
\end{proof}

\begin{proof}[Proof of Theorem~\ref{thm:exist}]
For $F=k$ or $K$, let $\SB_F$ be the monoid of stable birational classes
$\langle V\rangle$ of integral $F$-varieties. Let $\Lef=[\bA^1_F]$.
By \cite[Proposition~2.7]{LL03} and \cite[Theorem~2.4.2]{NS}, we have
$$
 K_0(\mathrm{Var}_F)/(\Lef)\simeq\ZZ[\SB_F],\qquad
 [V]\longmapsto\langle V\rangle
$$
for $V$ smooth, projective and integral. This is a ring isomorphism
since products of such varieties are integral over the algebraically
closed field $F$. By \cite[Corollary~3.1.4]{NS}, the motivic volume
sends $\Lef$ to $\Lef$. We then have a ring homomorphism
$$
 \operatorname{Vol}_{\mathrm{sb}}\colon\ZZ[\SB_K]\longrightarrow\ZZ[\SB_k].
$$
By Proposition~\ref{prop:model} and its proof, the base change of
$\widetilde{\mathcal X}$ to $k[[t]]$ by $\tau\mapsto t$ is a regular
projective flat model. Indeed, the morphism is smooth away from $Y$
and is given \'etale locally by $f'y=t$ along $Y$. The generic fiber
becomes $X_K$ over $K$. Since $A$ and $Z$ have multiplicity one, the
motivic volume is $[A\setminus Y]+[Z\setminus Y]+(1-\Lef)[Y]$.
Reducing modulo $\Lef$, we get\phantomsection\label{eq:volume}
$$
 \operatorname{Vol}_{\mathrm{sb}}(\langle X_K\rangle)
 =\langle A\rangle+\langle Z\rangle-\langle Y\rangle.
$$
Since $B'\times P_0$ is rational and dominates $A$, the variety $A$ is
unirational. If $A$ and $Y$ were stably birational, then $Y$ would be
unirational. This is impossible since $Y$ dominates $D$ and $g(D)>1$. Hence
$\langle A\rangle\ne\langle Y\rangle$.
By Lemma~\ref{lem:diff} with $n=1$, $\langle Z\rangle\ne\langle Y\rangle$.
Thus $\langle Y\rangle$ has coefficient $-1$ in the
\hyperref[eq:volume]{above formula}.
If $X_K$ were stably rational, its volume would be the class of a point,
a contradiction.

Finally, $|K|=|\CC|^{\aleph_0}=|\CC|$. Hence the algebraically closed
fields $K$ and $\CC$ have the same transcendence degree over $\QQ$.
Fixing an abstract isomorphism $K\simeq\CC$, we get the desired sixfold
$X$ by Lemma~\ref{lem:total}.
\end{proof}

\begingroup
\setlength{\bibitemsep}{.25\baselineskip}
\setcounter{biburlbreakpenalty}{10000}
\printbibliography
\endgroup
\end{document}